\documentclass[11pt,reqno]{amsart}

\usepackage[T1]{fontenc}
\usepackage{lmodern}
\usepackage{amsmath,amssymb,amsthm,mathtools}
\usepackage{microtype}
\usepackage[a4paper,margin=30mm]{geometry}
\usepackage[colorlinks=true,linkcolor=blue,citecolor=blue,urlcolor=blue]{hyperref}
\usepackage[nameinlink,noabbrev]{cleveref}

\numberwithin{equation}{section}

\newtheorem{theorem}{Theorem}[section]

\newtheorem{lemma}[theorem]{Lemma}

\theoremstyle{definition}

\theoremstyle{remark}
\newtheorem{remark}[theorem]{Remark}

\newcommand{\Real}{\operatorname{Re}}

\newcommand{\D}{\mathbb D}
\newcommand{\Hp}{\mathbb H}
\newcommand{\R}{\mathbb R}
\newcommand{\Hil}{\mathcal H}
\newcommand{\dd}{\,\mathrm d}
\newcommand{\norm}[1]{\left\lVert #1\right\rVert}

\title[The   norm of the Hilbert matrix operator  ]
{The norm of the Hilbert matrix operator on negatively indexed weighted Bergman spaces }

\author{ Songxiao Li  and Mengmeng Zhou }

\address{Songxiao Li\\   Department of Mathematics, Shantou University, Shantou 515063, Guangdong, P.R. China.  }
\email{jyulsx@163.com}

 \thanks{Corresponding author: Songxiao Li.}

\address{Mengmeng Zhou\\   Department of Mathematics, Shantou University, Shantou 515063, Guangdong, P.R. China.  }
\email{25mmzhou@stu.edu.cn}

\date{}
\subjclass[2020]{30H20, 47B38} 

\begin{document}

\begin{abstract}
We prove that the Hilbert matrix operator on $A_\alpha^p$ has norm
\[
 \frac{\pi}{\sin(\pi(\alpha+2)/p)}
\]
for $-1<\alpha<0$ and $p>\alpha+2$.

\vskip 3mm \noindent{\it Keywords}: Hilbert matrix, weighted Bergman space, operator norm, Poisson integral. 

\end{abstract}

\maketitle

\section{Introduction}
The Hilbert matrix is   $\mathcal{H}=(\frac{1}{n+k+1})_{n,k\ge 0}$. It was introduced by Hilbert in 1894.   The classical Hilbert inequality states that, for nonnegative sequences $(a_k)$ and $(b_n)$,
\begin{align*}
 \sum_{n,k\ge0}\frac{a_k b_n}{n+k+1} \leq \frac{\pi}{\sin(\pi/p)}
 \left(\sum_{k\ge0}a_k^p\right)^{1/p}
 \left(\sum_{n\ge0}b_n^q\right)^{1/q},
\end{align*}
where $p,q\in(1,\infty)$ satisfy $\frac{1}{p}+\frac{1}{q}=1$. Applying this inequality gives
\begin{equation*}
\left( \sum_{i = 0}^{\infty}\left| \sum_{j = 0}^{\infty}\frac{a_{j}}{i + j + 1}\right|^{p}\right)^{1/p} \leq \frac{\pi}{\sin \frac{\pi}{p}} \left( \sum_{k = 0}^{\infty}|a_{k}|^{p}\right)^{1/p}=\frac{\pi}{\sin\frac{\pi}{p}} \left\| \{a_n\} \right\|_{\ell^p}.
\end{equation*}
Consequently, $\mathcal{H}\colon \ell^p \to \ell^p$ is bounded for all $p\in(1,\infty)$.  

For a polynomial $f(z)=\sum_{k\ge0}a_kz^k$, the matrix defines an analytic function on $\D$. Indeed,
\begin{align*}
 \Hil f(z)
 &=\sum_{n\ge0}\left(\sum_{k\ge0}\frac{a_k}{n+k+1}\right)z^n =\int_0^1\sum_{k\ge0}a_kt^k\sum_{n\ge0}(tz)^n\dd t\\
 &=\int_0^1\frac{f(t)}{1-tz}\dd t.
\end{align*}
In 2000, Diamantopoulos and Siskakis \cite{DS} studied this operator on Hardy spaces. They used the representation
\[
 \Hil f(z)=\int_0^1\frac{f(\varphi_t(z))}{1-(1-t)z}\dd t,
 \qquad
 \varphi_t(z)=\frac{t}{1-(1-t)z},
\]
and proved the upper bound $\pi/\sin(\pi/p)$ on $H^p$ for $p\ge2$.
In 2008, Dostani\'c, Jevti\'c and Vukoti\'c \cite{DJV} obtained the exact norm
\[
 \norm{\mathcal{H}}_{H^p\to H^p}=\frac{\pi}{\sin(\pi/p)},
 \qquad 1<p<\infty .
\]

The corresponding problem on Bergman spaces was studied by Diamantopoulos \cite{Di} in 2004. He proved that $\Hil$ is bounded on $A^p$ if and only if $p>2$ and gave a sharp upper estimate for $p\ge4$. In 2008, Dostani\'c, Jevti\'c and Vukoti\'c \cite{DJV} obtained the lower estimate for all $p>2$. Thus the norm was known for $p\ge4$. In 2018, Bo\v{z}in and Karapetrovi\'c \cite{BK} settled the case $2<p<4$. Another proof was given by Lindstr\"om, Miihkinen and Wikman \cite{LMW} in 2019. The result is
\[
 \norm{\Hil}_{A^p\to A^p}=\frac{\pi}{\sin(2\pi/p)},
 \qquad p>2.
\]

We now turn to weighted Bergman spaces $A_\alpha^p$ with $\alpha>-1$.   Jevti\'c and Karapetrovi\'c \cite{JK} showed that $\Hil$ is bounded if and only if $p>\alpha+2$.   In 2018, Karapetrovi\'c \cite{K} proved that
\begin{equation}\label{lower}
 \norm{\Hil}_{A_\alpha^p\to A_\alpha^p}
 \geq\frac{\pi}{\sin(\pi(\alpha+2)/p)}
 \qquad(p>\alpha+2).
\end{equation}
He conjectured that equality holds for all $\alpha>-1$ and $p>\alpha+2$, and proved equality for $\alpha\ge0$ and $p\ge2(\alpha+2)$.

For positive $\alpha$, several authors enlarged the range of $p$ for which the formula holds. In 2021, Lindstr\"om, Miihkinen and Wikman \cite{LMW21} proved equality for
\[
 \alpha+2+\sqrt{\alpha^2+\tfrac72\alpha+3}
 \le p<2(\alpha+2).
\]
Karapetrovi\'c \cite{K21} improved this range in the same year. In 2023, Dmitrovi\'c and Karapetrovi\'c \cite{DK} proved equality for
\[
 p\ge 2+\frac{3\alpha}{4}
 +\sqrt{\left(2+\frac{3\alpha}{4}\right)^2-\frac{\alpha+2}{2}}.
\]
In 2024, Dai \cite{Dai} proved the formula for all $p>\alpha+2$ when $\alpha=1$ or $0<\alpha\le1/47$. 

In 2026, Bao, Tian and Wulan \cite{BTW} proved equality for $0\le\alpha<p-2$ under the condition
\[
 \alpha\le
 \frac{6p^3-29p^2+17p-2+2p\sqrt{6p^2-11p+4}}
 {(3p-1)^2}.
\]
In a preprint, Wulan, Zhou and Zhu \cite{WZZ} proved equality for $p=2,4,6,8,10$ in the full admissible range of $\alpha$. They also gave counterexamples to the conjecture for positive $\alpha$. Thus the formula in \eqref{lower} need not be the norm for general positive weights.

For negative $\alpha$, Karapetrovi\'c \cite{K21} gave an explicit upper bound in 2021. Bralovi\'c and Karapetrovi\'c \cite{BrK} improved the bound for $-1/2<\alpha<0$ in 2022. Dai \cite{Dai} proved equality for $p\ge2(\alpha+2)$ in 2024. In 2025, Norrbo \cite{N} gave a better upper bound for $\alpha+2<p<2(\alpha+2)$.  Setting $a=(\alpha+2)/p$, his bound takes the form
\[
 \int_{-1}^{1}(1-t^2)^{a-1}
 \left(\frac{(1+t)^{p(1-2a)}+(1-t)^{p(1-2a)}}{2}\right)^{1/p}\dd t ,
\]
 which is strictly greater than the right-hand side of \eqref{lower}.
The case $p=2$ was proved in \cite{WZZ}. For $-1<\alpha<0$, it remains    to determine the norm on the two intervals
\[
 \alpha+2<p<2 \qquad\text{and}\qquad 2<p<2(\alpha+2).
\]   

The purpose of this paper is to prove the formula for all negative $\alpha$.

\begin{theorem}\label{thm}
Let $-1<\alpha<0$ and $p>\alpha+2$. Then
\[
 \norm{\Hil}_{A_\alpha^p\to A_\alpha^p}
 =\frac{\pi}{\sin(\pi(\alpha+2)/p)}.
\]
\end{theorem}

The main new contribution of this paper is the sharp upper estimate in the range \(\alpha+2<p<2(\alpha+2)\). Our approach gives a unified proof throughout this interval, including the previously established Hilbert-space case \(p=2\), and thus completes the negative-index case of Karapetrović's original conjecture.

 To prove the upper bound for $\alpha+2<p<2(\alpha+2)$, we use the Cayley transform to transfer the problem to the right
half-plane. The resulting integral involves the values of a
holomorphic function at $1+r(w+1)$, $r>0$. By the Poisson formula, each such value can be expressed as an average over the vertical line $rw+is$, $s\in\R$.
For fixed $r$ and $s$, the map $w\mapsto rw+is$ is an automorphism
of the half-plane. Under this change of variables, the desired norm
estimate reduces to an inequality for the transformed weight, which
we prove by comparing circular means on the unit disk. The same proof works throughout $\alpha+2<p<2(\alpha+2)$, including $p=2$.
 The key feature of our approach is that, instead of estimating the norm of each weighted composition operator separately, we exploit a Poisson representation and control the transformed weight after averaging over affine automorphisms of the half-plane.

The paper is organized as follows. Section 2 presents the preliminary estimates.
Section 3 contains the proof of Theorem~\ref{thm}.

\section{Preliminaries}
Let $H(\mathbb{D})$ denote the space of analytic functions on $\mathbb{D}$. For $0<p<\infty$ and $f\in H(\mathbb{D})$, define the integral means by
$$
 M_{p}(r,f)=\left(\frac{1}{2\pi}\int_{0}^{2\pi}|f(re^{i\theta})|^{p}\,d\theta \right)^{\frac{1}{p}}, \qquad 0\le r<1.
$$
The subharmonicity of $|f|^p$ implies that $M_p(r,f)$ is nondecreasing in $r$ (see \cite{Duren}).

Let $ 0 < p < \infty $  and $ -1 < \alpha < \infty $. The weighted Bergman space $ A^p_\alpha  $ is the space of all $ f \in H(\mathbb{D}) $ such that
\[
\|f\|^p_{ A^p_\alpha } = \int_{\mathbb{D}} |f(z)|^p \, \dd A_\alpha(z) < \infty,
\]
where $\dd A(z) $ is the normalized area measure on $ \mathbb{D} $ and $ \dd A_\alpha(z) = (\alpha + 1)(1 - |z|^2)^\alpha \, \dd A(z) $.

For $x,y>0$, the beta function $B(x,y)$ has the integral representations
\begin{equation*}
B(x,y)=\int_{0}^{1}t^{x-1}(1-t)^{y-1}\,dt=\int_{0}^{\infty}\frac{t^{x-1}}{(1+t)^{x+y}}\,dt.
\end{equation*}
For $0<x<1$, Euler's reflection formula gives
\begin{equation*}
B(x,1-x)=\frac{\pi}{\sin(\pi x)}.
\end{equation*}

For $\alpha>-1$ and $p>\alpha+2$, set $a=(\alpha+2)/p$.
In particular, $p>1$ and $0<a<1$. We use Euler's formula
\[
 \frac{\pi}{\sin(\pi a)}
 =\int_0^1 t^{a-1}(1-t)^{-a}\dd t
 =\int_0^\infty\frac{r^{a-1}}{1+r}\dd r .
\]

The next lemma identifies the matrix and integral representations
of $\Hil$ on weighted Bergman spaces \cite{K}.
\begin{lemma}\label{basic}
Let $\alpha>-1$ and $p>\alpha+2$. For every $f\in A_{\alpha}^{p}$, the integral defining $\Hil f$ converges and defines a holomorphic function on $\D$. If $f_n\to f$ in $A_\alpha^p$, then $\Hil f_n\to\Hil f$ locally uniformly on $\D$. 
Moreover, if $f(z)=\sum_{k=0}^{\infty}a_kz^k\in A_\alpha^p$, then
\[
\mathcal{H}f(z)
=\sum_{n=0}^{\infty}
\left(\sum_{k=0}^{\infty}\frac{a_k}{n+k+1}\right)z^n
=\int_0^1\frac{f(t)}{1-tz}\,dt,
\qquad z\in\mathbb D.
\]
\end{lemma}

In the proof that follows, we transfer the problem from the unit disk to the right half-plane
\[
 \mathbb H=\{w=x+iy\in\mathbb C:x>0\},
\]
equipped with the normalized area measure 
$\dd A(w)=\dd x\,\dd y/\pi$. For complex powers on $\mathbb H$,
we use the branch determined by $-\pi/2<\arg w<\pi/2$. Under the Cayley transformation
\[
 z=\frac{w-1}{w+1},\qquad
 w=\frac{1+z}{1-z},
\]
we introduce the transformed function
\[
 F(w)=(Uf)(w)
 :=\frac{1}{w+1}
 f\!\left(\frac{w-1}{w+1}\right),
\]
together with the weight
\[
 m(w):=(\Real w)^\alpha
 |w+1|^{p-2(\alpha+2)}.
\]
The following lemma describes how this transformation relates the weighted Bergman norm and the Hilbert matrix operator to their half-plane counterparts.

\begin{lemma}\label{affine}
Let $\alpha>-1$ and $p>\alpha+2$. For every holomorphic function $f$ on $\D$,
\begin{equation}\label{normid}
 \norm{f}_{A_\alpha^p}^p=(\alpha+1)4^{\alpha+1}
 \int_\Hp |F(w)|^p m(w)\dd A(w).
\end{equation}
The identity holds in $[0,\infty]$. For a polynomial $f$, we have for $w\in\Hp$,
\begin{equation}\label{cayley}
 (U\Hil f)(w)=\int_1^\infty\frac{F(u)}{u+w}\dd u .
\end{equation}
For $\zeta=r+is\in\Hp$, the measure
\begin{equation}\label{mu}
 \dd\mu_a(\zeta)=\frac{\sin(\pi(\alpha+2)/p)}{\pi}\,\frac{r^{a-1}}{|1+\zeta|^2}\dd A(\zeta)
\end{equation}
has total mass one. For the same polynomial $f$ we have
\begin{align}
 (U\Hil f)(w)&=\int_0^\infty F\bigl(1+r(w+1)\bigr)
                         \frac{\dd r}{1+r},\label{ray}\\
 (U\Hil f)(w)&=\frac{\pi}{\sin(\pi(\alpha+2)/p)}\int_\Hp r^{1-a}F(rw+is)\dd\mu_a(\zeta).\label{aff}
\end{align}
\end{lemma}

\begin{proof}
Under the Cayley transformation $z=(w-1)/(w+1)$, we have
\[
\frac{dz}{dw}=\frac{2}{(w+1)^2},
\]
and hence
\[
dA(z)=\frac{4}{|w+1|^4}\,dA(w),
\qquad
1-|z|^2=\frac{4\operatorname{Re}w}{|w+1|^2}.
\]
Since $f(z)=(w+1)F(w)$, it follows that
\[
|f(z)|^p(1-|z|^2)^\alpha\,dA(z)
=4^{\alpha+1}|F(w)|^p
(\operatorname{Re}w)^\alpha
|w+1|^{p-2(\alpha+2)}\,dA(w).
\]
Integrating both sides and multiplying by $\alpha+1$, we obtain~\eqref{normid}.

Now let $f$ be a polynomial. In the integral for $\Hil f(z)$,
put $t=(u-1)/(u+1)$. As $t$ runs from $0$ to $1$, $u$ runs
from $1$ to $\infty$, and
\[
 f(t)=(u+1)F(u),\qquad \dd t=\frac{2\dd u}{(u+1)^2},\qquad
 1-tz=\frac{2(u+w)}{(u+1)(w+1)}.
\]
Consequently,
\[
 \Hil f(z)=\int_1^\infty
 (u+1)F(u)\frac{(u+1)(w+1)}{2(u+w)}\frac{2\dd u}{(u+1)^2}
 =(w+1)\int_1^\infty\frac{F(u)}{u+w}\dd u .
\]
Dividing both sides by $w+1$ then gives \eqref{cayley}.

For real $w>0$, put $u=1+r(w+1)$ in \eqref{cayley}. Since $u+w=(1+r)(w+1)$ and $\dd u=(w+1)\dd r$, we obtain \eqref{ray} on the positive real axis. To extend this identity to $\Hp$, we show that both sides are holomorphic there. Let $M=\max_{|z|\leq1}|f(z)|$. For every $v\in\Hp$, we have
\[
 |F(v)|
 =\frac{1}{|1+v|}
 \left|f\left(\frac{v-1}{v+1}\right)\right|
 \leq\frac{M}{|1+v|}.
\]
Since $w\in\Hp$ and $r>0$,
\[
 |2+r(w+1)|
 \geq\Real(2+r(w+1))
 =2+r(1+\Real w)
 \geq2+r.
\]
It follows that
\begin{equation*}
 \frac{|F(1+r(w+1))|}{1+r} \leq\frac{M}{(1+r)|2+r(w+1)|} \leq\frac{M}{(1+r)(2+r)}
 \leq\frac{M}{(1+r)^2}.
\end{equation*}
Hence, for every $R>0$,
\[
 \sup_{w\in\Hp}
 \int_R^\infty
 \frac{|F(1+r(w+1))|}{1+r}\dd r
 \leq M\int_R^\infty\frac{\dd r}{(1+r)^2}
 =\frac{M}{1+R}\to0,
\]
as $R \to \infty$. Thus the integral
\[
 \int_0^\infty F(1+r(w+1))\frac{\dd r}{1+r}
\]
converges uniformly on $\Hp$. Since
\[
 w\longmapsto
 \int_0^R F(1+r(w+1))\frac{\dd r}{1+r}
\]
is holomorphic on $\Hp$ for every $R>0$, the Weierstrass convergence theorem shows that the integral over $(0,\infty)$ is holomorphic on $\Hp$. By Lemma~\ref{basic}, $\Hil f$ is holomorphic on $\D$. Since the Cayley map $w\mapsto(w-1)/(w+1)$ maps $\Hp$
holomorphically into $\D$ and $w+1\neq0$ on $\Hp$, the function
\[
 (U\Hil f)(w)
 =\frac{1}{w+1}
 (\Hil f)\!\left(\frac{w-1}{w+1}\right)
\]
is holomorphic on $\Hp$. Since the two functions coincide on $(0,\infty)$, the identity
theorem gives
\[
 (U\Hil f)(w)
 =\int_0^\infty F(1+r(w+1))\frac{\dd r}{1+r},
 \qquad w\in\Hp.
\]

To derive \eqref{aff}, we first write the Poisson formula for the right half-plane. Let $\mathbb H^+=\{z\in\mathbb C:\Im z>0\}$ and let $g\in H^\infty(\Hp)\cap C(\overline{\Hp})$. Define
\[
 h(z)=g(-iz),\qquad z\in\mathbb H^+.
\]
Since $\Real(-iz)=\Im z$, we have
\[
 h\in H^\infty(\mathbb H^+)
 \cap C(\overline{\mathbb H^+}).
\]
Applying the Poisson formula
\cite[Theorem~7.5, p.~148]{ABR}
to the real and imaginary parts of $h$ at $ic$ with $c>0$, we obtain
\begin{equation*}
 g(c)=h(ic)
 =\frac{1}{\pi}\int_\R\frac{c\,h(t)}{c^2+t^2}\dd t=\frac{1}{\pi}\int_\R
 \frac{c\,g(-it)}{c^2+t^2}\dd t=\frac{1}{\pi}\int_\R
 \frac{c\,g(is)}{c^2+s^2}\dd s,
\end{equation*}
where the last equality follows from $s=-t$.

Fix $w=x+iy\in\Hp$ and $r>0$. For $\Real v\geq0$,
\[
 \Real(rw+v)\geq rx>0,
 \qquad
 |F(rw+v)|
 \leq\frac{M}{|1+rw+v|}
 \leq\frac{M}{1+rx}.
\]
Thus $g(v)=F(rw+v)$ is bounded and holomorphic on $\Hp$ and extends continuously to the imaginary axis. Applying the Poisson formula with $c=1+r$, we obtain
\[
 F\bigl(1+r(w+1)\bigr)
 =\frac1\pi\int_\R
 \frac{(1+r)F(rw+is)}{(1+r)^2+s^2}\dd s.
\]
Let $\zeta=r+is$. Since
\[
 \frac1\pi\int_\R
 \frac{\dd s}{(1+r)^2+s^2}=\frac1{1+r},
 \qquad
 1+rx\geq\min(1,x)(1+r),
\]
Fubini's theorem gives
\begin{align*}
 \int_\Hp
 \frac{|F(rw+is)|}{|1+\zeta|^2}\dd A(\zeta)&=\frac1\pi\int_0^\infty\int_\R
 \frac{|F(rw+is)|}{(1+r)^2+s^2}\dd s\dd r\\
 &\quad\leq M\int_0^\infty
 \frac{\dd r}{(1+r)(1+rx)}\\
 &\quad\leq\frac{M}{\min(1,x)}
 \int_0^\infty\frac{\dd r}{(1+r)^2}
 =\frac{M}{\min(1,x)}<\infty.
\end{align*}
We now substitute the Poisson formula into \eqref{ray} and apply Fubini's theorem to obtain
\begin{align*}
 (U\Hil f)(w)
 &=\int_0^\infty
 \left[
 \frac1\pi\int_\R
 \frac{(1+r)F(rw+is)}{(1+r)^2+s^2}\dd s
 \right]\frac{\dd r}{1+r}\\
 &=\frac1\pi\int_0^\infty\int_\R
 \frac{F(rw+is)}{(1+r)^2+s^2}\dd s\dd r\\
 &=\int_\Hp
 \frac{F(rw+is)}{|1+\zeta|^2}\dd A(\zeta).
\end{align*}
By the definition of $\mu_a$ and Fubini's theorem,
\begin{align*}
 \int_\Hp\dd\mu_a(\zeta)&
 =\frac{\sin(\pi(\alpha+2)/p)}{\pi}\int_0^\infty r^{a-1}\left[\frac1\pi\int_\R\frac{\dd s}{(1+r)^2+s^2}\right]\dd r\\
 & =\frac{\sin(\pi(\alpha+2)/p)}{\pi}\int_0^\infty\frac{r^{a-1}}{1+r}\dd r=1.
\end{align*}
Finally,
\[
 \frac{\pi}{\sin(\pi(\alpha+2)/p)} r^{1-a}\dd\mu_a(\zeta)
 =\frac{\dd A(\zeta)}{|1+\zeta|^2},
\]
thus
\[
 (U\Hil f)(w)
 =\frac{\pi}{\sin(\pi(\alpha+2)/p)}\int_\Hp r^{1-a}F(rw+is)\dd\mu_a(\zeta).
\]
This proves \eqref{aff}.
\end{proof}

The change of variables $v=rw+is$ in the integral arising from \eqref{aff} yields
\[
 |w+1|^{p-2(\alpha+2)}
 =r^{2(\alpha+2)-p}
 |v+\overline{\zeta}|^{p-2(\alpha+2)}.
\]
The following lemma provides the key estimate for the average of the resulting weight with respect to $\mu_a$.

\begin{lemma}\label{small}
Let $-1<\alpha<0$ and $\alpha+2<p<2(\alpha+2)$. For every $v\in\Hp$,
\begin{equation}\label{weight}
 \int_\Hp |v+\bar\zeta|^{p-2(\alpha+2)}\dd\mu_a(\zeta)<|v+1|^{p-2(\alpha+2)} .
\end{equation}
\end{lemma}

\begin{proof}
Assume $p<2(\alpha+2)$. Since $p>\alpha+2$ and $-1<\alpha<0$, we have
\[
 2a+p-2(\alpha+2)
 =\frac{p^2-2p(\alpha+2)+2(\alpha+2)}{p}
 =\frac{(p-\alpha-2)^2-\alpha(\alpha+2)}{p}
 >0.
\]
Hence,
\[
 0<2(\alpha+2)-p<2a.
\]
Dividing both sides of \eqref{weight} by $|v+1|^{p-2(\alpha+2)}$, we see that it suffices to prove
\[
 \int_\Hp
 \left|\frac{v+1}{v+\bar\zeta}\right|^{2(\alpha+2)-p}
 \dd\mu_a(\zeta)<1.
\]
We first establish the corresponding estimate for the exponent $2a$. That is,
\[
 \int_\Hp
 \left|\frac{v+1}{v+\bar\zeta}\right|^{2a}
 \dd\mu_a(\zeta)<1.
\]
Let $\eta=(v-1)/(v+1)$ and $\xi=(\zeta-1)/(\zeta+1)$. Then $\eta,\xi\in\D$. Substituting $\zeta=(1+\xi)/(1-\xi)$ yields
\[
 v+\bar\zeta=\frac{(v+1)(1-\eta\bar\xi)}{1-\bar\xi},\quad
 r=\frac{1-|\xi|^2}{|1-\xi|^2},\quad
 |1+\zeta|^2=\frac4{|1-\xi|^2}.
\]
Using $\dd A(\zeta)=4|1-\xi|^{-4}\dd A(\xi)$ in \eqref{mu}, we get
\begin{align*}
 \dd\mu_a(\zeta)
 &=\frac{\sin(\pi(\alpha+2)/p)}{\pi}\left(\frac{1-|\xi|^2}{|1-\xi|^2}\right)^{a-1}
   \frac{\dd A(\xi)}{|1-\xi|^2}\\
 &=\frac{\sin(\pi(\alpha+2)/p)}{\pi}\frac{(1-|\xi|^2)^{a-1}}{|1-\xi|^{2a}}\dd A(\xi).
\end{align*}
Hence,
\begin{align}
 \int_\Hp\left|\frac{v+1}{v+\bar\zeta}\right|^{2a}\dd\mu_a(\zeta)
 &=\frac{\sin(\pi(\alpha+2)/p)}{\pi}\int_\D\frac{|1-\bar\xi|^{2a}}{|1-\eta\bar\xi|^{2a}}\cdot \frac{(1-|\xi|^2)^{a-1}}{|1-\xi|^{2a}}\dd A(\xi)\nonumber\\
 &=\frac{\sin(\pi(\alpha+2)/p)}{\pi}\int_\D
 \frac{(1-|\xi|^2)^{a-1}}{|1-\eta\bar\xi|^{2a}}\dd A(\xi).\label{disk}
\end{align}
Since $1/(1-z)$ is holomorphic on $\D$, the function $|1-z|^{-2a}$
is subharmonic there. Its circular means are therefore
nondecreasing with the radius. For $0<t<1$, write $\xi=t e^{i\theta}$. The circular mean at
radius $t|\eta|$ is at most the mean at radius $t$. Hence
\[
 \int_0^{2\pi}|1-\eta t e^{-i\theta}|^{-2a}\dd\theta <\int_0^{2\pi}|1-t e^{i\theta}|^{-2a}\dd\theta .
\]
Integrating both sides with respect to $\frac{\sin(\pi(\alpha+2)/p)}{\pi^2}\,t(1-t^2)^{a-1}\dd t$ from $0$ to $1$, the right side of \eqref{disk} is at most
\[
 \frac{\sin(\pi(\alpha+2)/p)}{\pi}\int_\D\frac{(1-|\xi|^2)^{a-1}}{|1-\xi|^{2a}}\dd A(\xi)
 =\int_\Hp\dd\mu_a=1.
\]
Since $0<\frac{2(\alpha+2)-p}{2a}<1$, $u\mapsto u^{\frac{2(\alpha+2)-p}{2a}}$ is concave.
Jensen's inequality for the probability measure $\mu_a$ gives
\begin{equation*}
 \int_\Hp
 \left|\frac{v+1}{v+\bar\zeta}\right|^{2(\alpha+2)-p}
 \dd\mu_a(\zeta)\quad\leq
 \left(
 \int_\Hp
 \left|\frac{v+1}{v+\bar\zeta}\right|^{2a}
 \dd\mu_a(\zeta)
 \right)^{\frac{2(\alpha+2)-p}{2a}}\quad< 1.
\end{equation*}
Consequently,
\[
 \int_\Hp
 |v+\bar\zeta|^{p-2(\alpha+2)}
 \dd\mu_a(\zeta)
 < |v+1|^{p-2(\alpha+2)},
\]
which completes the proof.
\end{proof}

\section{Proof of the main theorem}
\begin{proof}[Proof of Theorem~\ref{thm}]
Since $p>\alpha+2>1$, the lower bound of Karapetrovi\'c \cite{K}
gives
\[
 \norm{\Hil}_{A_\alpha^p\to A_\alpha^p}
 \geq \frac{\pi}{\sin(\pi(\alpha+2)/p)} .
\]
It therefore suffices to prove the reverse inequality.

Suppose first that $p\ge 2(\alpha+2)$. For $-1<\alpha<0$, Dai \cite{Dai} gives
\[
 \norm{\Hil}_{A_\alpha^p\to A_\alpha^p}
 \leq \frac{\pi}{\sin(\pi(\alpha+2)/p)} .
\]
This settles the range $p\ge 2(\alpha+2)$. It remains to consider $\alpha+2<p<2(\alpha+2)$. In this range $1/2< a<1$ and $p-2(\alpha+2)<0$. Let $f$ be a polynomial and put $F=Uf$. By \eqref{normid}, we have
\begin{equation*}
 \norm{f}_{A_\alpha^p}^p
 =(\alpha+1)4^{\alpha+1}
 \int_\Hp |F(w)|^p m(w)\dd A(w),
\end{equation*}
and
\begin{equation*}
 \norm{\Hil f}_{A_\alpha^p}^p
 =(\alpha+1)4^{\alpha+1}
 \int_\Hp |(U\Hil f)(w)|^p m(w)\dd A(w).
\end{equation*}
Hence, the inequality
\[
 \norm{\Hil f}_{A_\alpha^p}
 < \frac{\pi}{\sin(\pi(\alpha+2)/p)}\norm{f}_{A_\alpha^p}
\]
is equivalent to
\begin{equation}\label{target}
 \int_\Hp |(U\Hil f)(w)|^p m(w)\dd A(w)
 < \left(\frac{\pi}{\sin(\pi(\alpha+2)/p)}\right)^p
 \int_\Hp |F(w)|^p m(w)\dd A(w).
\end{equation}
We first verify that the integrand in \eqref{aff} is bounded as a function of $\zeta$ for each fixed $w$. Fix $w=x+iy\in\Hp$. By the definition of $F$,
\[
 r^{1-a}|F(rw+is)|
 \leq
 \max_{|z|\leq1}|f(z)|
 \frac{r^{1-a}}{1+rx}.
\]
Since $0<a<1$ and $x>0$, we have
\[
 \frac{r^{1-a}}{1+rx}
 =x^{a-1}\frac{(rx)^{1-a}}{1+rx}
 \leq x^{a-1},
 \qquad r>0.
\]
Hence, for each fixed $w=x+iy\in\Hp$,
\[
 \sup_{\zeta=r+is\in\Hp}
 r^{1-a}|F(rw+is)|
 \leq x^{a-1}\max_{|z|\leq1}|f(z)|
 <\infty.
\]
Since $\mu_a(\Hp)=1$ and $z\mapsto |z|^p$ is convex,
\eqref{aff} and Jensen's inequality give
\begin{align*}
 |(U\Hil f)(w)|^p &= \left(\frac{\pi}{\sin(\pi(\alpha+2)/p)}\right)^p\left|\int_\Hp r^{1-a}F(rw+is)\dd\mu_a(\zeta)\right|^p\\
 &\leq \left(\frac{\pi}{\sin(\pi(\alpha+2)/p)}\right)^p\int_\Hp r^{p(1-a)}|F(rw+is)|^p\dd\mu_a(\zeta).
\end{align*}
Multiplying by $m(w)$ and integrating with respect to $w$, we apply Fubini's theorem to the nonnegative integrand on the right-hand side, which yields
\begin{align*}
 &\int_\Hp |(U\Hil f)(w)|^p m(w)\dd A(w)\\
 \leq & \left(\frac{\pi}{\sin(\pi(\alpha+2)/p)}\right)^p\int_\Hp\left(\int_\Hp
 r^{p(1-a)}|F(rw+is)|^p m(w)\dd A(w)\right)\dd\mu_a(\zeta).
\end{align*}
For each fixed $\zeta=r+is\in\Hp$, the affine transformation
$v=rw+is$ is an automorphism of $\Hp$, with
\[
 x=\frac{\Real v}{r},
 \qquad
 w+1=\frac{v+\bar\zeta}{r},
 \qquad
 \dd A(w)=r^{-2}\dd A(v).
\]
Since $pa=\alpha+2$, we obtain
\begin{align*}
 r^{p(1-a)}m(w)\dd A(w)
 &=r^{p(1-a)}
 \left(\frac{\Real v}{r}\right)^\alpha
 \left|\frac{v+\bar\zeta}{r}\right|^{p-2(\alpha+2)}
 r^{-2}\dd A(v)\\
 &=r^{\alpha+2-pa}
 (\Real v)^\alpha
 |v+\bar\zeta|^{p-2(\alpha+2)}\dd A(v)\\
 &=(\Real v)^\alpha
 |v+\bar\zeta|^{p-2(\alpha+2)}\dd A(v).
\end{align*}
Combining the preceding identities with Fubini's theorem and Lemma~\ref{small}, we obtain
\begin{align*}
 &\int_\Hp |(U\Hil f)(w)|^p m(w)\dd A(w)\\
\leq & \left(\frac{\pi}{\sin(\pi(\alpha+2)/p)}\right)^p \int_\Hp |F(v)|^p(\Real v)^\alpha
       \left(\int_\Hp |v+\bar\zeta|^{p-2(\alpha+2)}\dd\mu_a(\zeta)\right)\dd A(v)\\
 < & \left(\frac{\pi}{\sin(\pi(\alpha+2)/p)}\right)^p \int_\Hp |F(v)|^p(\Real v)^\alpha
              |v+1|^{p-2(\alpha+2)}\dd A(v)\\
 =&\left(\frac{\pi}{\sin(\pi(\alpha+2)/p)}\right)^p \int_\Hp |F(v)|^p m(v)\dd A(v).
\end{align*}
This proves \eqref{target}. Multiplying both sides by $(\alpha+1)4^{\alpha+1}$ and using
\eqref{normid} gives
\[
 \norm{\Hil f}_{A_\alpha^p}^{p}
 <
 \left(
 \frac{\pi}{\sin(\pi(\alpha+2)/p)}
 \right)^p
 \norm{f}_{A_\alpha^p}^{p}.
\]

Let $f\in A_\alpha^p$. By the density of polynomials in $A_\alpha^p$,
we can choose polynomials $(f_n)_{n\geq1}$ converging to $f$ in norm.
By Lemma~\ref{basic}, $\Hil f_n$ then converges locally
uniformly to $\Hil f$ on $\D$. In particular,
\[
 \lim_{n\to\infty}\norm{f_n-f}_{A_\alpha^p}=0,\qquad
 \lim_{n\to\infty}\Hil f_n(z)=\Hil f(z)\quad(z\in\D).
\]
Applying Fatou's lemma to $|\Hil f_n|^p$ with respect to $\dd A_\alpha$ and using the estimate for polynomials, we obtain
\begin{align*}
 \norm{\Hil f}_{A_\alpha^p}^p
 &=(\alpha+1)\int_\D \lim_{n\to\infty}|\Hil f_n(z)|^p
                   (1-|z|^2)^\alpha\dd A(z)\\
 &\leq\liminf_{n\to\infty}\norm{\Hil f_n}_{A_\alpha^p}^p\\
 &< \left(\frac{\pi}{\sin(\pi(\alpha+2)/p)}\right)^p\lim_{n\to\infty}\norm{f_n}_{A_\alpha^p}^p\\
 &= \left(\frac{\pi}{\sin(\pi(\alpha+2)/p)}\right)^p\norm{f}_{A_\alpha^p}^p .
\end{align*}
Thus the integral representation defines the unique bounded extension of the Hilbert matrix to $A_\alpha^p$, which satisfies
\[
 \norm{\Hil}_{A_\alpha^p\to A_\alpha^p}
 \leq
 \frac{\pi}{\sin(\pi(\alpha+2)/p)},
 \qquad \alpha+2<p< 2(\alpha+2).
\]
Combining this estimate with the upper bound for $p\ge 2(\alpha+2)$ and Karapetrovi\'c's lower bound \cite{K}, we obtain
\[
 \norm{\Hil}_{A_\alpha^p\to A_\alpha^p}
 =
 \frac{\pi}{\sin(\pi(\alpha+2)/p)},
 \qquad p>\alpha+2.
\]
This completes the proof.
\end{proof}

\begin{remark}
Combining Theorem 1.1 with Norrbo's result on the essential norm, we conclude that the operator norm and the essential norm of the Hilbert matrix operator coincide on \(A_\alpha^p\) whenever \(-1<\alpha<0\) and \(p>\alpha+2\).
 \end{remark}

\bigskip

\noindent\textbf{Data Availability.} Data sharing is not applicable for this article as no datasets were generated or analyzed during the current study.
\medskip

 \noindent\textbf{Funding.}   Not applicable.
 
 \bigskip

\noindent\textbf{Conflict of interest.} The authors declare no competing interests.

\end{document}